\documentclass[11pt,reqno]{amsart}
\usepackage[T1]{fontenc}
\usepackage{lmodern}
\usepackage{amssymb}
\usepackage[letterpaper,hcentering,textwidth=6.23in,top=1.03in,bottom=1.03in,
            includeheadfoot,headheight=14pt,headsep=15pt,footskip=24pt]{geometry}
\usepackage[expansion=false]{microtype}
\usepackage[hidelinks]{hyperref}

\theoremstyle{plain}
\newtheorem{theorem}{Theorem}[section]
\newtheorem{corollary}[theorem]{Corollary}
\newtheorem{lemma}[theorem]{Lemma}
\newtheorem{proposition}[theorem]{Proposition}

\newcommand{\vp}{\nu_p}
\newcommand{\ce}[1]{\left\lceil #1\right\rceil}
\newcommand{\N}{\mathbb N}
\newcommand{\e}{\mathrm e}

\hypersetup{
  pdftitle={Counting equality cases in a bound for the p-adic valuation of the sum of divisors},
  pdfauthor={Han Chen and Chang Liu},
  bookmarksdepth=2
}

\begin{document}

\title[Equality cases in a bound for $\nu_p(\sigma(n))$]{Counting equality cases in a bound for the\\
$p$-adic valuation of the sum of divisors}

\author{Han Chen}
\address[Han Chen]{School of Mathematics and Statistics, Hainan University,
No.~58 Renmin Avenue, Haikou 570228, China}
\email{hchen@hainanu.edu.cn}

\author{Chang Liu}
\address[Chang Liu]{Mathematisches Institut, Georg-August-Universit\"at G\"ottingen,
Bunsenstra\ss e~\mbox{3--5}, 37073 G\"ottingen, Germany}
\email{changliu.mathematic@gmail.com}
\thanks{Chang Liu is the corresponding author.}


\begin{abstract}
Let $\sigma(n)$ denote the sum of the positive divisors of $n$, and
let $E(x)$ be the number of integers $2\leq n\leq x$ such that
$\nu_p(\sigma(n))=\lceil\log_p n\rceil$ for some odd prime $p$.
Write $B(x)$ for the number of integers in this range with $\sigma(n)$
prime, and $D(x)$ for the number of distinct primes up to $x$
in the image of $\sigma$. We prove that both $E(x)-B(x)$ and
$B(x)-D(x)$ are $O_\varepsilon(x^\varepsilon)$ for every
$\varepsilon>0$. Let $P(y)$ be the number of primes $q\leq y$ such
that $q^2+q+1$ is prime. For each $F\in\{E,B,D\}$ we obtain
$F(x)=P(\sqrt{x})+O(x^{1/4}/(\log x)^2)$ and the unconditional
bound $F(x)\ll\sqrt{x}/(\log x)^2$. The proof combines a bound
uniform in $p$ with finiteness theorems for repunits of fixed length
that are perfect powers or take equal values.
\end{abstract}

\maketitle

\section{Introduction}
Write $\sigma(n)=\sum_{d\mid n}d$ and let $\vp(m)$ denote the
$p$-adic valuation of $m$. For an odd prime $p$, Amdeberhan,
Moll, Sharma and Villamizar \cite{AMSV} proved the inequality
\[
 \vp(\sigma(n))\leq\ce{\log_p n}
\]
under additional hypotheses on the prime powers dividing $n$.
Zhao and Chen \cite[Theorem~1.1]{ZC} proved it for every positive
integer $n$. We ask how often equality holds when $p$ varies.

For real $x\geq3$, put
\begin{align*}
 \mathcal E_p(x)&=\{2\leq n\leq x:\vp(\sigma(n))=\ce{\log_p n}\},\\
 E(x)&=\#\bigcup_{p\ \text{odd prime}}\mathcal E_p(x),\\
 B(x)&=\#\{2\leq n\leq x:\sigma(n)\text{ is prime}\}.
\end{align*}
Here $n$ ranges over integers, and each $n$ in the union is counted only once.
If $\sigma(n)=p$ is prime, then $p>n\geq2$ and
$\vp(\sigma(n))=\ce{\log_p n}=1$. Hence $E(x)-B(x)$ counts
the integers $n$ in this union with $\sigma(n)$ composite.

Assuming the Nagell--Ljunggren and Goormaghtigh conjectures,
Zhao and Chen \cite[Theorem~1.5]{ZC} showed that for $p>31$ and
$n\geq2$, equality forces $\sigma(n)=p$. Our first result gives an
unconditional bound for $E(x)-B(x)$.

\begin{theorem}\label{main}
For every $\varepsilon>0$ we have
\[
 0\leq E(x)-B(x)\ll_\varepsilon x^\varepsilon.
\]
\end{theorem}

We also count the distinct prime values of $\sigma$ up to $x$. Put
\[
 D(x)=\#\{p\leq x:p\text{ prime},\ p=\sigma(n)
                  \text{ for some integer }n\geq2\}.
\]
Every solution $n$ of $\sigma(n)=p$ satisfies $n<p$. Thus
$B(x)-D(x)$ comes from two sources: repeated prime values $p\leq x$,
and prime values $\sigma(n)>x$ with $n\leq x$.

\begin{theorem}\label{distinct}
For every real $x\geq3$,
\[
 0\leq B(x)-D(x)\leq E(x^2)-B(x^2)+\lfloor\log_2 x\rfloor.
\]
In particular, for every $\varepsilon>0$,
$B(x)-D(x)\ll_\varepsilon x^\varepsilon$ and
$E(x)=D(x)+O_\varepsilon(x^\varepsilon)$.
\end{theorem}

The identity $\sigma(16)=\sigma(25)=31$ illustrates the first
source. Both $16$ and $25$ are counted in $B(31)$, whereas $31$ is counted
only once in $D(31)$. Their product $400$ satisfies $31<400<31^2$
and $\sigma(400)=31^2$. This construction explains the term
$E(x^2)-B(x^2)$ in Theorem~\ref{distinct}. For the second source,
$B(4)-D(4)=1$ because $\sigma(4)=7>4$.

Theorems~\ref{main} and~\ref{distinct} reduce all three counts to a
question about simultaneous prime values.

\begin{corollary}\label{count}
Let $P(y)$ be the number of primes $q\leq y$ such that $q^2+q+1$ is prime.
For $F\in\{E,B,D\}$,
\[
 F(x)=P(\sqrt{x})+O\left(\frac{x^{1/4}}{(\log x)^2}\right),\qquad
 F(x)\ll \frac{\sqrt{x}}{(\log x)^2}.
\]
\end{corollary}

The upper bound for $E(x)$ removes both conjectures
from the counting estimate in \cite[Corollary~1.2(b)]{ZC}.
The count there includes $n=1$ and hence equals $E(x)+1$.
The pointwise classification for $p>31$ is a separate question.
Part~(a) of the same corollary counts the primes $p\leq x$ for which
$\vp(\sigma(n))=\ce{\log_p n}$ for some integer $n\geq2$, with no
upper bound on $n$. We return to that count
in Section~\ref{sec:prime}.

\subsection*{Notation and strategy}
Unless otherwise specified, $p$ is an odd prime and $q,r$ are primes;
$a,b,j,m$ are positive integers, and $s$ is a nonnegative integer.
We write $\N=\{1,2,\ldots\}$, $\N_0=\N\cup\{0\}$ and use natural
logarithms unless a base is indicated. Write
$R_m(z)=\sum_{i=0}^{m-1}z^i$ for $m\in\N$. In particular,
$\sigma(q^a)=R_{a+1}(q)$ for $a\in\N$, and we call $a+1$ the
length of the sum. Implied constants are absolute unless a dependence
is indicated.

Let $\mathcal P(x)$ be the set of odd primes $p$ for which some
$n\in\mathcal E_p(x)$ has $\sigma(n)$ composite. Then
\begin{equation}\label{cover}
 E(x)-B(x)\leq\#\mathcal P(x)
 \sup_{p\ \text{odd prime}}\#\mathcal E_p(x).
\end{equation}
For each fixed $p$, the polylogarithmic bound of Zhao and Chen
\cite[Theorem~1.4]{ZC} is stronger in $x$ than our estimate below.
Here the primes vary with $x$, and the definition of $\mathcal P(x)$
does not require $p\leq x$. We prove that for every fixed integer
$H\geq3$,
\[
 \#\mathcal P(x)\ll_H 1+x^{1/H}\log x,\qquad
 \sup_{p\ \text{odd prime}}\#\mathcal E_p(x)
       \leq\exp\big(O(\sqrt{\log x})\big).
\]
The second bound comes from counting the possible lengths and
exponents in the sums $R_m(q)=p^s$. Each such length $m\geq2$
is a prime divisor of $p-1$.

For the first bound, if $n\in\mathcal E_p(x)$ has $\sigma(n)$
composite, then either some factor $\sigma(q^a)$ equals $p^s$ with
$s\geq2$, or two factors $\sigma(q^a)$ and $\sigma(r^b)$ with
$q\neq r$ both equal $p$. For example, $\sigma(81)=11^2$ and
$11<81<11^2$ illustrate the first case, while $400$ illustrates
the second. If all the lengths involved are at most $H$, finiteness
theorems leave only finitely many possible primes $p$. A longer sum has
base at most $x^{1/H}$. We can therefore choose $H$ in terms of
$\varepsilon$ alone before letting $x$ tend to infinity.

\section{A uniform bound for a single prime}
We write $q^a\parallel n$ when $q^a\mid n$ but $q^{a+1}\nmid n$,
and $\omega(d)$ for the number of distinct prime factors of $d$.
The next lemma records the restrictions in
\cite[Lemmas~2.1 and~2.2]{ZC}. We include a proof to show how the
prime divisors of $p-1$ enter.

\begin{lemma}\label{order}
Suppose $q$ is prime, $p$ is an odd prime and $R_m(q)=p^s$
with $m\geq2$ and $s\geq1$. Then $m$ is prime and equals the
multiplicative order of $q$ modulo $p$. In particular $m\mid p-1$.
\end{lemma}
\begin{proof}
We have $q\ne p$ since $R_m(q)\equiv1\pmod q$.
If $q\equiv1\pmod p$, then $p\mid m$ and $R_p(q)\mid R_m(q)$.
Writing $q=1+pt$, we get
\[
 R_p(q)\equiv p+pt\sum_{j=0}^{p-1}j\equiv p\pmod{p^2}
\]
because $p$ is odd. This would give $R_p(q)=p$, although its
$p$ terms sum to more than $p$. Let $d$ be the multiplicative order of
$q$ modulo $p$. Then $d>1$, and $d\mid m$ since $p\mid q^m-1$.

Suppose $m=uv$ with integers $u,v>1$. Both factors in
\[
 R_m(q)=R_u(q)R_v(q^u)
\]
are greater than $1$, so both are divisible by $p$. The first divisibility
gives $q^u\equiv1\pmod p$. The second now gives
$0\equiv R_v(q^u)\equiv v\pmod p$.
Thus $p\mid m$, so $R_p(q)\mid R_m(q)$ and $p\mid R_p(q)$.
Consequently $q^p\equiv1\pmod p$, giving $d\mid p$.
This contradicts $d>1$ and $d\mid p-1$. Thus $m$ is prime and
$d=m$.
\end{proof}

\begin{proposition}\label{uniform}
Let $p$ be an odd prime and $x\geq3$. Put $L=\log x$, $S_0=\lfloor L/\log p\rfloor+1$ and
$h=\omega(p-1)$. For an absolute constant $C$ we have
\[
 \#\mathcal E_p(x)\leq
 \exp\big(2\sqrt{hS_0}+C(\log(2L))^2\big).
\]
In particular, uniformly for all odd primes $p$,
$\#\mathcal E_p(x)\leq\exp(O(\sqrt{\log x}))$.
\end{proposition}
\begin{proof}
For $n\in\mathcal E_p(x)$ write
\[
 n=\prod_{i=1}^t q_i^{a_i},\qquad
 \sigma(q_i^{a_i})=k_i p^{s_i},\quad p\nmid k_i,
\]
where the $q_i$ are distinct primes, $a_i,k_i\geq1$ and $s_i\geq0$.
By multiplicativity, $S=\sum_i s_i=\ce{\log_p n}$. In particular,
$p^S\geq n$, and hence
\begin{equation}\label{prod}
 \prod_i k_i=\frac{\sigma(n)}{p^S}\leq\frac{\sigma(n)}n
 =\sum_{d\mid n}\frac1d\leq1+L.
\end{equation}
We also have
\begin{equation}\label{budget}
 \sum_i(a_i+s_i)\leq L/\log 2+L/\log 3+1\leq 4L.
\end{equation}
For given $p,a,s,k$ with $a\geq1$, there is at most one possible
base $q$, since $1+q+\cdots+q^a$ increases strictly for $q\geq2$.

First consider the indices with $k_i>1$. By \eqref{prod} there are
at most $J=\lfloor\log(1+L)/\log 2\rfloor$ such indices.
By \eqref{prod} and \eqref{budget} each triple $(a_i,s_i,k_i)$ has
at most $M=(\lfloor4L\rfloor+1)^3$ possibilities. Ordering the
triples by their corresponding primes $q_i$ gives at most
\[
 \sum_{j=0}^J M^j\leq (J+1)M^J
 =\exp\big(O((\log(2L))^2)\big)
\]
possibilities, including the empty list.

For the remaining indices $k_i=1$, so $s_i\geq1$.
By Lemma~\ref{order} the length $a_i+1$ belongs to the set
$\mathcal L_p$ of prime divisors of $p-1$. The pairs $(a_i+1,s_i)$
are distinct, since they determine the bases. Thus we need only
count finite subsets $F\subseteq\mathcal L_p\times\N$ of weight
\[
 w(F)=\sum_{(m,s)\in F}s\leq S\leq S_0.
\]
For every real $u>0$ we obtain
\begin{align*}
 \sum_{w(F)\leq S_0}1
 &\leq \e^{uS_0}\prod_{s\geq1}(1+\e^{-us})^h\\
 &\leq\exp\left(uS_0+\frac{h}{\e^u-1}\right)
 \leq\exp(uS_0+h/u).
\end{align*}
To see the first inequality, expand the product first for $s\leq S_0$.
Each admissible subset occurs with weight $\e^{-uw(F)}$, which
becomes at least one after multiplication by $\e^{uS_0}$. Adding
the remaining factors can only increase the product. The second
inequality follows from $\log(1+z)\leq z$ and the geometric series.
Taking $u=\sqrt{h/S_0}$ and multiplying by the bound for the indices
with $k_i>1$ proves the first assertion, since allowing incompatible
choices only increases the upper bound.

If $\mathcal E_p(x)$ is nonempty, then $p\leq\sigma(n)\leq
x(1+L)$ for some $n\leq x$. Hence $\log p\leq2L$ and
\[
 hS_0\leq\frac{\log p}{\log 2}
       \left(\frac L{\log p}+1\right)\leq\frac{3L}{\log2}.
\]
Since $(\log(2L))^2=O(\sqrt L)$, the uniform bound follows.
\end{proof}

\section{Local obstructions to \texorpdfstring{$\sigma(n)$}{sigma(n)} being prime}
The following estimate is closely related to \cite[Lemma~3.2]{ZC}.
Here we assume $\sigma(q^a)=p$ and allow $p\mid k$ in the second
factor. We give a direct proof.

\begin{lemma}\label{two}
Let $p$ be an odd prime, let $q,r$ be distinct primes, and let
$a,b,k\in\N$, $s\in\N_0$ with $k\geq2$. If
$\sigma(q^a)=p$ and $\sigma(r^b)=kp^s$, then $p^{1+s}<q^ar^b$.
\end{lemma}
\begin{proof}
If $k\geq3$, then
\[
 \frac{p^{1+s}}{q^ar^b}<
 \frac1k\frac q{q-1}\frac r{r-1}\leq\frac3k\leq1,
\]
since the two primes are distinct. Suppose $k=2$. Since $\sigma(r^b)$
is even, $r$ must be odd and $b+1=2v$ for some $v\in\N$. Then $s\geq1$ and
\[
 p^s=R_v(r)\frac{r^v+1}{2}.
\]
If $v>1$, both factors are greater than $1$, so $p$ divides both $r^v-1$
and $r^v+1$, which is impossible. Thus $b=1$ and
$r=2p^s-1\geq2p-1\geq5$. For $q\geq3$ we obtain
\[
 \frac{p^{1+s}}{q^ar}
 =\frac{\sigma(q^a)}{q^a}\frac{r+1}{2r}
 <\frac32\cdot\frac65\cdot\frac12=\frac9{10}<1.
\]
For $q=2$ we have $2^a=(p+1)/2$, so
\[
 \frac{p^{1+s}}{2^ar}=\frac{p(r+1)}{(p+1)r}<1
\]
because $r>p$.
\end{proof}

We record a consequence of equality that also applies when
$\sigma(n)$ is prime. In the notation of Proposition~\ref{uniform},
if $k_i\geq2$, then
\begin{equation}\label{impure}
 p^{s_i}=\frac{\sigma(q_i^{a_i})}{k_i}
 <q_i^{a_i}\frac{q_i}{2(q_i-1)}\leq q_i^{a_i}.
\end{equation}
If this held for all $i$, multiplication would give $p^S<n$.
Thus every $n\in\mathcal E_p(x)$ has at least one prime power
$q_i^{a_i}\parallel n$ with $\sigma(q_i^{a_i})=p^{s_i}$ and $s_i\geq1$.

\begin{lemma}\label{split}
Let $p$ be an odd prime and let $n\in\mathcal E_p(x)$ have
$\sigma(n)$ composite. At least one of the following holds.
\begin{enumerate}
\item[\textup{(i)}] For some prime $q$ and integers $a\geq1$, $s\geq2$,
we have $q^a\parallel n$ and $\sigma(q^a)=p^s$.
\item[\textup{(ii)}] There are distinct primes $q,r$ and positive integers
$a,b$ such that $q^a\parallel n$, $r^b\parallel n$ and
$\sigma(q^a)=\sigma(r^b)=p$.
\end{enumerate}
\end{lemma}
\begin{proof}
Suppose neither (i) nor (ii) holds. By the preceding observation
some $k_i$ equals $1$. Since (i) fails, each such index has $s_i=1$.
Since (ii) fails, there is exactly one such index, say
$i=1$. As $\sigma(n)$ is composite, $t\geq2$.
By Lemma~\ref{two}, applied to the first two factors,
\[
 p^{s_1+s_2}<q_1^{a_1}q_2^{a_2}.
\]
Multiplying by \eqref{impure} for all $i\geq3$ gives $p^S<n$,
a contradiction.
\end{proof}

\section{A variable cutoff for the lengths}
For lengths at least three, the two cases of Lemma~\ref{split} lead to
the Nagell--Ljunggren and Goormaghtigh equations, respectively.
Finiteness for each fixed choice of lengths will suffice.

\begin{lemma}\label{finite}
Fix an integer $H\geq3$. The following two sets of primes are finite.
\begin{enumerate}
\item[\textup{(i)}] Primes $p$ for which $R_m(q)=p^s$ with $q$ prime,
$3\leq m\leq H$ and $s\geq2$.
\item[\textup{(ii)}] Primes $p$ for which $R_m(q)=R_j(r)=p$ with
$q,r$ distinct primes and $3\leq m,j\leq H$.
\end{enumerate}
\end{lemma}
\begin{proof}
For (i), fix $m$ and put $f(T)=R_m(T)$. Its roots are precisely
the nontrivial $m$th roots of unity. They are simple, and
$d=\deg f=m-1\geq2$. Apply the results of B\'erczes, Evertse
and Gy\H ory \cite[Theorems~2.1--2.3]{BEG} with number field
$\mathbb Q$, only the archimedean place, and coefficient $1$
on the right of $f(z)=y^s$. The ring of integers outside this
set of places is $\mathbb Z$. Since $y=p$ is neither zero nor a
root of unity, \cite[Theorem~2.3]{BEG} gives an effectively computable
constant $M(m)$ depending only on $m$ such that every solution with
$s\geq3$ satisfies $3\leq s\leq M(m)$. For each of these finitely
many exponents, \cite[Theorem~2.1]{BEG} bounds the heights of both
$z$ and $y$ in terms of $m$ and $s$.
Over the integers these are $\log\max(1,|z|)$ and
$\log\max(1,|y|)$, so there are only finitely many pairs $(z,y)$.

For $s=2$ and $d\geq3$ the corresponding assertion follows
from their Theorem~2.2. The remaining case $m=3$ ($d=2$) is not
covered by Theorem~2.2, which assumes $d\geq3$; here
\[
 q^2<q^2+q+1<(q+1)^2,
\]
so $R_3(q)$ is never a square. Taking the union over $m$ proves (i).

For (ii), $m=j$ would imply $q=r$. Interchanging the bases if
necessary, assume $m>j$. Monotonicity then implies $q<r$.
For fixed $m>j>2$, the theorem of Davenport, Lewis and
Schinzel \cite{DLS} on the Goormaghtigh equation gives only
finitely many solutions to $R_m(z)=R_j(w)$ with integers
$1<z<w$. See also \cite[pp.~91--92]{BGM}. The finitely many
choices of $(m,j)$ give (ii).
\end{proof}

\begin{proof}[Proof of Theorem~\ref{main}]
Fix $\varepsilon>0$ and choose an integer $H>\max\{2,2/\varepsilon\}$.
Let $\mathcal S_H$ be the union of $\{3\}$ and the two finite sets
in Lemma~\ref{finite}. Write $C(H)=\#\mathcal S_H$.

For $p\in\mathcal P(x)\setminus\mathcal S_H$, choose
$n\in\mathcal E_p(x)$ with $\sigma(n)$ composite and apply
Lemma~\ref{split}. A length of two would give $q+1=p^s$ for
some prime $q$ and $s\geq1$. Parity forces $q=2$ and hence $p=3$,
which we excluded. If all lengths in the resulting case of
Lemma~\ref{split} were at most $H$, Lemma~\ref{finite} would put
$p$ in $\mathcal S_H$.
Consequently there is a pair $(q,a)$ with
\[
 a\geq H,\qquad q^a\leq x,\qquad \sigma(q^a)=p^s,\quad s\geq1.
\]
For each pair there is at most one such prime, whether $s=1$
or $s>1$. It follows that
\begin{equation}\label{cutoff}
 \#\mathcal P(x)\leq C(H)+
 \sum_{H\leq a\leq\log x/\log2}\lfloor x^{1/a}\rfloor
 \leq C(H)+\frac{\log x}{\log2}x^{1/H}.
\end{equation}
Combining \eqref{cover}, \eqref{cutoff} and Proposition~\ref{uniform}
gives, for an absolute constant $C$,
\[
 E(x)-B(x)\leq
 \left(C(H)+\frac{\log x}{\log2}x^{1/H}\right)
 \exp(C\sqrt{\log x}).
\]
By our choice of $H$, we have $x^{1/H}\leq x^{\varepsilon/2}$.
Moreover,
\[
 (1+\log x)\exp(C\sqrt{\log x})\ll_\varepsilon x^{\varepsilon/2}.
\]
The result follows since $H$, and hence $C(H)$, depends only on
$\varepsilon$.
\end{proof}

\section{Counting distinct prime values}
For each prime $p$ let $b(p)=\#\{n\geq2:\sigma(n)=p\}$.
Every such $n$ is less than $p$, and multiplicativity forces
$n$ to be a prime power. In particular $b(2)=0$.

\begin{proposition}\label{repeat}
For $x\geq3$,
\[
 \sum_{\substack{p\leq x\\ b(p)\geq2}}(b(p)-1)
 \leq E(x^2)-B(x^2).
\]
Consequently, for every $\varepsilon>0$,
$\sum_{p\leq x,\,b(p)\geq2} b(p)\ll_\varepsilon x^\varepsilon$.
\end{proposition}
\begin{proof}
For each $p\leq x$ with $b(p)\geq2$ fix one preimage $u_p$.
Let $v$ be any other preimage of $p$. The prime powers $u_p$
and $v$ have distinct bases, since the divisor sum increases
strictly along the powers of a fixed prime. Thus
$\sigma(u_pv)=p^2$. Since $p=\sigma(v)<2v$ and $2\leq u_p<p$,
\[
 p<2v\leq u_pv<p^2\leq x^2.
\]
Hence $\ce{\log_p(u_pv)}=2=\vp(\sigma(u_pv))$, and $u_pv$
contributes to $E(x^2)-B(x^2)$. From $u_pv$ we recover $p$ via
$\sigma(u_pv)=p^2$, and then recover $v=(u_pv)/u_p$. Hence the map
$(p,v)\mapsto u_pv$ is injective, proving the inequality.
The last assertion follows from $b\leq2(b-1)$ for $b\geq2$ and
Theorem~\ref{main} with exponent $\varepsilon/2$.
\end{proof}

\begin{proof}[Proof of Theorem~\ref{distinct}]
We split $B(x)-D(x)$ as
\[
 B(x)-D(x)=
 \sum_{\substack{p\leq x\\ b(p)\geq2}}(b(p)-1)+U(x),
\]
where $U(x)$ counts prime powers $q^a\leq x$ with
$\sigma(q^a)>x$ prime. This identity holds because every preimage
of a prime $p\leq x$ is less than $x$. For each fixed exponent $a$
the intervals
\[
 [q^a,R_{a+1}(q))
\]
are disjoint as $q$ ranges over primes. Indeed, the binomial theorem
gives
\[
 R_{a+1}(q)=\sum_{i=0}^a q^i
 \leq \sum_{i=0}^a\binom ai q^i=(q+1)^a.
\]
At most one interval for each $a$ contains $x$, and hence
$U(x)\leq\lfloor\log_2 x\rfloor$. Proposition~\ref{repeat} now
gives the stated inequality. Apply Theorem~\ref{main} at $x^2$
with exponent $\varepsilon/2$ and at $x$ with exponent
$\varepsilon$ to obtain the remaining assertions.
\end{proof}

\section{Prime values of cyclotomic polynomials}
For each odd prime $\ell$ define
\[
 P_\ell(y)=\#\{q\leq y:q\text{ prime},\
 \Phi_\ell(q)\text{ prime}\},\qquad
 \Phi_\ell(T)=R_\ell(T).
\]
In particular $P_3=P$. If $\sigma(q^a)$ is prime,
Lemma~\ref{order} shows that $a+1$ is prime. The only possibility
with $a=1$ is $q=2$. Consequently, for $x\geq3$,
\begin{equation}\label{exact}
 B(x)=1+\sum_{\substack{\ell\ \text{odd prime}\\
                    \ell\leq 1+\log x/\log2}}
 P_\ell(x^{1/(\ell-1)}).
\end{equation}
The term $1$ counts $n=2$. Every other integer counted by $B(x)$ has
a unique form $q^{\ell-1}$, so no integer is counted twice even when
$\sigma$ repeats a prime value.

\begin{proposition}\label{expansion}
Fix an odd prime $r$ and let $r'$ be the next prime. For each
$F\in\{E,B,D\}$,
\[
 F(x)=\sum_{\substack{3\leq\ell\leq r\\ \ell\ \text{prime}}}
 P_\ell(x^{1/(\ell-1)})
 +O_r\left(\frac{x^{1/(r'-1)}}{(\log x)^2}\right).
\]
\end{proposition}
\begin{proof}
For every fixed odd prime $\ell$, Lemma~\ref{sieve} in the appendix
gives
\[
 P_\ell(y)\ll_\ell y/(\log y)^2\qquad(y\geq3).
\]
Suppose first that $x\geq3^{r'-1}$. Taking $\ell=r'$ and
$y=x^{1/(r'-1)}$ gives the required estimate for the first omitted
term, since $\log y=(\log x)/(r'-1)$. For larger lengths we use
$P_\ell(y)\leq y$ and $\ell-1\geq r'+1$.
Their total contribution is
\[
 O\big(x^{1/(r'+1)}\log x\big)
 =o_r\left(x^{1/(r'-1)}/(\log x)^2\right).
\]
This proves the assertion for $B$ by \eqref{exact}. Take
$\varepsilon=1/(2(r'-1))$ in Theorems~\ref{main} and
\ref{distinct} to obtain the other two cases.
Enlarging the implied constant covers $3\leq x<3^{r'-1}$.
\end{proof}

\begin{proof}[Proof of Corollary~\ref{count}]
Taking $r=3$ and $r'=5$ in Proposition~\ref{expansion} gives the
first assertion. Apply Lemma~\ref{sieve} with $\ell=3$ and
$y=\sqrt{x}$ for $x\geq9$ to obtain the second. The remaining
range is bounded.
\end{proof}

For example, the first three terms give
\[
 E(x)=P_3(x^{1/2})+P_5(x^{1/4})+P_7(x^{1/6})
       +O\left(\frac{x^{1/10}}{(\log x)^2}\right).
\]
These estimates give no lower bound for $P_\ell(y)$. In particular,
they leave open whether there are infinitely many primes $q$ for
which $q^2+q+1$ is prime.

\subsection*{The Bateman--Horn prediction}
Let $\rho(t)$ be the number of roots of $T(T^2+T+1)$ modulo a prime $t$.
By \eqref{localroots} below with $\ell=3$, we have
$\rho(t)=2+\chi(t)$, where $\chi$ is the nonprincipal character
modulo $3$. Define
\[
 \mathfrak S=\lim_{z\to\infty}
 \prod_{\substack{t\leq z\\t\ \text{prime}}}
 \frac{1-\rho(t)/t}{(1-1/t)^2}.
\]
The logarithm of each factor is $-\chi(t)/t+O(t^{-2})$.
Taking logarithms in Mertens' theorem for the two reduced residue
classes modulo $3$ \cite[Theorem~1]{W} and subtracting shows that
$\sum_t\chi(t)/t$ converges when summed over primes in increasing
order. Every factor is positive, hence $0<\mathfrak S<\infty$.
The convergence is not absolute since $|\chi(t)|=1$ for $t\ne3$.

The polynomials $T$ and $T^2+T+1$ are distinct and irreducible
over $\mathbb Q$, and their product takes the value $-1$ at $-1$.
The Bateman--Horn conjecture \cite{BH} for this pair predicts
$P(y)\sim\mathfrak S y/(2(\log y)^2)$.
Setting $x=y^2$ in Corollary~\ref{count} gives, for each
$F\in\{E,B,D\}$,
\[
 \frac{F(y^2)(\log y)^2}{y}
 =\frac{P(y)(\log y)^2}{y}+O(y^{-1/2}).
\]
Since $\log(y^2)=2\log y$ and $\mathfrak S>0$, we obtain
\begin{equation}\label{equivalence}
 F(x)\sim\frac{2\mathfrak S\sqrt{x}}{(\log x)^2}
 \quad\Longleftrightarrow\quad
 P(y)\sim\frac{\mathfrak S y}{2(\log y)^2}.
\end{equation}
The equivalence in \eqref{equivalence} holds unconditionally for
each of the three counts. The asymptotic formulas themselves remain
conjectural.

\section{Counting primes with witnesses of unrestricted size}\label{sec:prime}
Let $A(x)$ be the number of odd primes $p\leq x$ for which
$\vp(\sigma(n))=\ce{\log_p n}$ for some integer $n\geq2$ (with no
upper bound on $n$); we call such an $n$ a witness for $p$. For an
integer $K\geq1$, let $A_K(x)$ be the number of such primes $p\leq x$
having a witness $n$ with $\vp(\sigma(n))\leq K$. The count in
\cite[Corollary~1.2(a)]{ZC} is $A(x)+1$ for $x\geq3$, since it
also includes $p=2$ with witness $n=3$.

\begin{proposition}\label{bounded}
For each fixed $K\geq1$ and every $\varepsilon>0$,
\[
 D(x)=A_1(x),\qquad 0\leq A_K(x)-D(x)\ll_{K,\varepsilon}x^\varepsilon.
\]
More precisely, $A_K(x)$ is the number of odd primes $p\leq x$
such that $R_{a+1}(q)=p^s$ for some prime $q$, $a\geq1$ and
$1\leq s\leq K$.
\end{proposition}
\begin{proof}
Suppose $p$ is counted by $A_K(x)$ and let $n$ be a corresponding
witness. The observation following \eqref{impure}, applied with
$x=\max\{3,n\}$, gives a prime power $q^a\parallel n$
with $\sigma(q^a)=p^s$ and $s\geq1$. By multiplicativity,
$s\leq\vp(\sigma(n))\leq K$.

Conversely, if $R_{a+1}(q)=p^s$ with $1\leq s\leq K$, then
$q^a<p^s<2q^a$. Since $p>2$, we obtain $p^{s-1}<q^a<p^s$.
Hence $\ce{\log_p(q^a)}=s=\vp(\sigma(q^a))$, so $q^a$ is a
witness. Taking $K=1$ gives $A_1(x)=D(x)$, since $\sigma(n)$ can
be prime only when $n$ is a prime power, by multiplicativity.

If $p$ is counted by $A_K(x)$ but not by $D(x)$, then $s\geq2$.
Choose one such $q^a$ for each $p$. These choices are distinct
because a prime power $p^s$ determines $p$, and
$q^a<p^s\leq x^K$. Each chosen integer $q^a$ has $\sigma(q^a)$
composite. Their number is therefore at most $E(x^K)-B(x^K)$.
Theorem~\ref{main} with exponent $\varepsilon/K$ proves the bound.
\end{proof}

For each fixed $x$ we have $A(x)=\lim_{K\to\infty}A_K(x)$.
The estimate in Proposition~\ref{bounded} is not uniform in $K$.
The difficulty lies in primes for which every representation
$R_{a+1}(q)=p^s$ has large $s$. The square case of the
Nagell--Ljunggren equation settles all even exponents.

\begin{corollary}\label{square}
For every real $x\geq3$,
\[
 A_2(x)=D(x)+\mathbf{1}_{\{x\geq11\}}.
\]
\end{corollary}
\begin{proof}
By Proposition~\ref{bounded}, any prime contributing to
$A_2(x)-D(x)$ satisfies $R_{a+1}(q)=p^2$.
Consider more generally $R_{a+1}(q)=p^{2j}$ with $j\in\N$.
If $a=1$, parity gives $q=2$, so $p^{2j}=3$, which is impossible.
By \cite[Theorem~NL(i)]{BM}, the only squares of the form
$R_{a+1}(q)$ with $a\geq2$ and integer base $q>1$ are
\[
 R_5(3)=11^2,\qquad R_4(7)=20^2.
\]
Since $20$ is not a prime power, we must have $p^j=11$, hence
$p=11$ and $j=1$.

Conversely, $R_5(3)=121$ provides the witness $n=81$ for $11$.
No integer has divisor sum $11$. Such an integer would be a prime
power $q^a$ by multiplicativity. For $a=1$ this would require
$q=10$. For $a=2$ the sums at $2$ and $3$ are $7$ and $13$,
respectively, and for $a\geq3$ the least possible sum is $15$.
Thus the extra prime is counted precisely when $x\geq11$.
\end{proof}

\begin{corollary}\label{even}
For every integer $j\geq2$ and every real $x\geq3$,
\[
 A_{2j}(x)=A_{2j-1}(x).
\]
\end{corollary}
\begin{proof}
By Proposition~\ref{bounded}, a prime first counted at $K=2j$
would require $R_{a+1}(q)=p^{2j}$. The proof of
Corollary~\ref{square} forces $j=1$.
\end{proof}

\subsection*{The unrestricted count}
By Corollaries~\ref{square} and~\ref{even}, any prime other than $11$
counted by $A(x)-D(x)$ first appears at some odd $K\geq3$. Under the
Nagell--Ljunggren conjecture for positive integers
\cite[Conjecture~1.1]{ZC}, we obtain
\[
 A(x)=D(x)+1\qquad(x\geq11).
\]
Indeed, at the first such $K$, Proposition~\ref{bounded} gives
$R_{a+1}(q)=p^K$. Parity excludes $a=1$. For $a\geq2$ and $K\geq3$,
the only conjectured solution is $R_3(18)=7^3$, whose base is
composite. Thus $A(x)=A_2(x)$, and Corollary~\ref{square} gives
the formula. This argument does not require the Goormaghtigh
conjecture.

\appendix
\setcounter{equation}{0}
\renewcommand{\theequation}{\thesection\arabic{equation}}
\renewcommand{\theHequation}{appendix.\thesection.\arabic{equation}}
\section{An upper-bound sieve for the polynomial pairs}
We give the details of the Selberg sieve argument (see \cite{HR})
to make clear which estimates depend on $\ell$.

\begin{lemma}\label{sieve}
For each fixed odd prime $\ell$ and $y\geq3$ we have
$P_\ell(y)\ll_\ell y/(\log y)^2$.
\end{lemma}
\begin{proof}
Write $f(T)=T\Phi_\ell(T)$ and let $\rho_\ell(d)$ be the number of
roots of $f$ modulo $d$, with $\rho_\ell(1)=1$. For every prime $t$, including $2$,
\begin{equation}\label{localroots}
 \rho_\ell(t)=
 \begin{cases}
 2 & t=\ell,\\
 \ell & t\equiv1\pmod\ell,\\
 1 & \text{otherwise}.
 \end{cases}
\end{equation}
Indeed, zero is always a root. In characteristic $\ell$ we have
$\Phi_\ell(T)=(T-1)^{\ell-1}$. Otherwise the additional roots
are the elements of order $\ell$ in the cyclic group
$\mathbb F_t^\times$. Thus $0<\rho_\ell(t)<t$.

For squarefree integers $d\geq1$, put $g(d)=\rho_\ell(d)/d$ and
$h(d)=\prod_{t\mid d}\frac{g(t)}{1-g(t)}$, with the product over prime
divisors and $h(1)=1$. Both functions are multiplicative by the
Chinese remainder theorem. Throughout this proof, all summation
indices $d,e,m$ are positive squarefree integers. Put $Q=y^{1/12}$ and
$G(Q)=\sum_{m\leq Q}h(m)$. We claim that
\[
 P_\ell(y)\leq Q+y/G(Q)+O(Q^6).
\]
Choose real weights by the triangular system
\[
 \sum_{\substack{d\leq Q\\m\mid d}}\lambda_d g(d)
       =\frac{\mu(m)h(m)}{G(Q)}\qquad(m\leq Q),
\]
where $\mu$ is the M\"obius function. Inverting over multiples gives
\[
 \lambda_d g(d)=\frac{\mu(d)}{G(Q)}
       \sum_{\substack{m\leq Q\\ d\mid m}}h(m),
\]
so $\lambda_1=1$ and $|\lambda_d|\leq1/g(d)\leq d$.
Every prime $q>Q$ counted by $P_\ell(y)$ has both $q$ and
$\Phi_\ell(q)$ prime and greater than $Q$. Therefore
\begin{align*}
 P_\ell(y)&\leq Q+
 \sum_{1\leq n\leq y}\left(\sum_{\substack{d\leq Q\\d\mid f(n)}}
 \lambda_d\right)^2\\
 &\leq Q+y\sum_{d,e\leq Q}\lambda_d\lambda_e g([d,e])+O(Q^6),
\end{align*}
where $[d,e]$ denotes the least common multiple. For each pair
$(d,e)$, each root of $f$ modulo $[d,e]$ contributes
$y/[d,e]+O(1)$ integers $1\leq n\leq y$, so the error before
multiplying by $\lambda_d\lambda_e$ is at most
$\rho_\ell([d,e])\leq Q^2$.
There are at most $Q^2$ pairs and $|\lambda_d\lambda_e|\leq Q^2$,
giving the stated error. Multiplicativity gives
$g([d,e])=g(d)g(e)/g((d,e))$.
Since $1/g((d,e))=\sum_{m\mid(d,e)}1/h(m)$, with $(d,e)$ the
greatest common divisor, the quadratic form equals
\[
 \sum_{m\leq Q}\frac1{h(m)}
 \left(\sum_{\substack{d\leq Q\\m\mid d}}\lambda_d g(d)\right)^2
 =\frac1{G(Q)}.
\]

It remains to bound $G(Q)$ from below. All sums and products indexed
by $t$ below are over primes. By \eqref{localroots} and Mertens'
theorem for arithmetic progressions \cite[Theorem~1]{W},
\[
 \sum_{t\leq z}g(t)=
 \sum_{t\leq z}\frac1t+
 (\ell-1)\sum_{\substack{t\leq z\\t\equiv1\pmod\ell}}\frac1t
 +O(1)=2\log\log z+O_\ell(1).
\]
Thus $W(z)=\prod_{t\leq z}(1+h(t))\gg_\ell(\log z)^2$,
since $1+h(t)=(1-g(t))^{-1}$. Put $M=\prod_{t\leq z}t$.
Expanding the product and using the classical Mertens estimate
$\sum_{t\leq z}(\log t)/t=\log z+O(1)$ gives
\[
 \sum_{m\mid M}h(m)\log m
 = W(z)\sum_{t\leq z}g(t)\log t
 \leq W(z)\ell(\log z+O(1)).
\]
Choose $z=Q^{1/(4\ell)}$. Dividing the last bound by $\log Q$, we see
that for $Q$ sufficiently large in terms of $\ell$, the terms with
$m>Q$ in $\sum_{m\mid M}h(m)$ contribute at most $W(z)/2$.
Hence $G(Q)\geq W(z)/2\gg_\ell(\log Q)^2$. Since $Q^6=y^{1/2}$ and $\log Q=(\log y)/12$, the claim yields
the lemma, after enlarging the implied constant for bounded $y$.
\end{proof}

\section*{Statements and Declarations}

\subsection*{Funding}
The first author was supported by the Research Start-up Fund of Hainan
University (Grant No.~XJ2500000552).

\subsection*{Use of generative AI}
During the preparation of this work, the authors used GPT-Astra 6.3
to explore possible approaches to the problems considered in this paper,
to assist in the development of certain mathematical arguments, and to
examine intermediate steps in the proofs.

The authors independently checked all arguments, calculations and
references, revised the proofs where necessary, and take full
responsibility for the correctness and originality of the results
presented in this paper.

\end{document}